\documentclass[11pt, reqno]{amsart}
\usepackage{amsaddr}
\usepackage{hyperref}

\hypersetup{colorlinks=true, linkcolor=blue, citecolor=blue, urlcolor=blue}
\usepackage[capitalize,nameinlink]{cleveref}
\author{Tirthankar Bhattacharyya and Ritul Duhan }
\address{Department of Mathematics, 	Indian Institute of Science, 	\\
Bangalore 560012, India}
\email{tirtha@iisc.ac.in, ritul2023@iisc.ac.in}

\usepackage{amsmath, color, bm, amscd, tikz-cd}
\usepackage{csquotes}
\usepackage{enumitem}
\usepackage{tikz}

\newtheorem{thm}{Theorem}[section]

\newtheorem{lem}[thm]{Lemma}

\newtheorem{prop}[thm]{Proposition}

\newtheorem{theorem}{Theorem}
\newtheorem{defn}[thm]{Definition}
\newtheorem{rem}[thm]{Remark}

\numberwithin{equation}{section}

\def\tilde{\widetilde}

\def\A{\mathcal{A}}
\def\cS{\mathcal{S}}
\def\B{\mathcal{B}}

\def\C{\mathbb{C}}

\def\epsilon{\varepsilon}

\def\F{\mathcal{F}}

\def\N{\mathbb{N}}

\def\phi{\varphi}
\def\R{\mathbb{R}}

\def\cS{\mathcal{S}}

\newcommand{\one}{\mathbf{1}}

\newcommand{\op}{\text{op}}
\DeclareRobustCommand{\rchi}{{\mathpalette\irchi\relax}}
\newcommand{\irchi}[2]{\raisebox{\depth}{$#1\chi$}} 
\NewCommandCopy{\oldH}{\H}     
\renewcommand{\H}{\mathcal{H}} 

\begin{document}
	
	\title[Spectral truncations of compact hypergroups]{Spectral truncations: the compact hypergroup case}

	\begin{abstract}\sloppy
		We study the quantum Gromov-Hausdorff convergence of finite-dimensional spectral truncations for compact metric hypergroups. Given a compact metric hypergroup $(X, d)$ and its associated compact quantum metric space $(\mathcal{A}, L_\mathcal{A})$ of real-valued Lipschitz functions, we compress $\mathcal{A}$ onto finite-dimensional representation subspaces $L^2(X)_\Lambda = \bigoplus_{\pi \in \Lambda} \text{Trig}_\pi(X)$ via orthogonal projections $P_\Lambda$ corresponding to finite subsets of irreducible representations $\Lambda \subseteq \widehat{X}$. Unlike the case of compact groups, hypergroups lack unitary representation theory and regular isometric group actions. To overcome this fundamental obstruction, we introduce a new framework based on positivity-preserving summability weights and non-negative summation kernels that generalize classical Fej\'er-type kernels. We prove that the sequence of compressed compact quantum metric spaces $(\mathcal{A}_\Lambda, L_\Lambda)$ converges to $(\mathcal{A}, L_\mathcal{A})$ in quantum Gromov-Hausdorff distance as $\Lambda \to \infty$. Furthermore, we construct an explicit realization of this convergence using normalized Jacobi polynomial expansions on the compact Jacobi hypergroup $[-1, 1]$.
	\end{abstract}
	\maketitle
	\vspace{-2mm}
    
	{\footnotesize \noindent 2020 Mathematics Subject Classification:  33C45, 43A62, 46L87, 47L25, 58B34. \\
		Keywords: Order-unit space, hypergroup, state space, Spectral truncation, quantum Gromov-Hausdorff distance. }

    \medskip
    \noindent \textbf{Funding:}
    {\footnotesize {T. Bhattacharyya is supported by the J C Bose Fellowship JCB/2021/000041 of SERB and R. Duhan is supported by the Prime Minister's Research Fellowship (PMRF ID 0202985) of the Government of India. This research is supported by the DST FIST program-2021 [TPN-700661].}}

    \smallskip
	  \noindent \textbf{Acknowledgment:}
    {\footnotesize {
    		The authors thank Prof. E. K. Narayanan for highlighting the work of Askey and Gasper \cite{AG76} on positive Jacobi polynomial sums. 

     \smallskip
     \noindent \textbf{Disclosure on AI:} The computations in Theorem \ref{thm:example} were carried out with the help of Gemini 3.8 Flash and independently verified by the authors. This version is also used to improve writing.}}

\section{Introduction}
	
    \subsection{Background} \sloppy In Alain Connes' non-commutative geometry ~\cite{Connes}, geometric and topological properties of a space are encoded algebraically through operator algebras and spectrally through Dirac like operators. A central topic in quantum geometry and theoretical physics is the approximation of infinite-dimensional continuum spaces by finite-dimensional quantum spaces. To endow such approximations with a rigorous metric topology, Rieffel introduced the theory of \emph{compact quantum metric spaces} and the \emph{quantum Gromov-Hausdorff distance} \cite{Rie00}, which measures exactly how close a finite quantum model is to the real continuous space. In classical metric geometry, a compact metric space $(X, d)$ is faithfully encoded by its algebra of Lipschitz functions $\mathrm{Lip}(X)$ equipped with the Lipschitz seminorm
        \[L(f) := \sup_{x \neq y} \frac{\vert{}f(x) - f(y)\vert{}}{d(x, y)}.\]
    The Lipschitz seminorm induces a metric $d_L$ on the state space $\mathcal{S}(C(X))$ (which identifies with the space of Radon probability measures $\mathcal{M}_1(X)$) via the Monge-Kantorovich-Wasserstein formula
        \[d_L(\mu, \nu) := \sup \left\{ \left\vert{} \int_X f \, d\mu - \int_X f \, d\nu \right\vert{} : f \in \mathrm{Lip}(X), \, L(f) \le 1 \right\}.\]
    By Kantorovich duality, $d_L$ metrizes the weak$^*$-topology on $\mathcal{S}(C(X))$.

    Extending this to the non-commutative setting, Rieffel defined a compact quantum metric space which is an order-unit space $A$ equipped with a seminorm $L$, termed a \emph{Lip-norm}, which induces a metric $d_L$ defined as 
    \[d_L(\sigma, \tau) := \sup \{ \vert{}\sigma(a) - \tau(a)\vert{} : a \in \mathcal{A}, \, L(a) \le 1 \}\]
    on the state space $\cS(A)$ that metrizes the weak$^*$-topology. A primary problem in non-commutative geometry is to construct canonical finite-dimensional approximations $(A_\Lambda, L_\Lambda)$ of an underlying quantum metric space $(A, L)$ and to establish their convergence in the quantum Gromov-Hausdorff distance ~\cite{Rie00}
     \begin{equation*}
        \lim_{\Lambda \to \infty} \text{dist}_q\Big( (A_\Lambda, L_\Lambda), (A, L) \Big) = 0.
    \end{equation*}

    A canonical method for constructing such finite-dimensional approximations is through \emph{spectral truncations} as defined in ~\cite{CvS21}. Given a Hilbert space $L^2(X)$ and an orthogonal projection $P_\Lambda$ onto a finite-dimensional spectral subspace, the compressed algebra $\A_\Lambda := P_\Lambda \A P_\Lambda$ inherits the structure of a finite-dimensional order-unit space. When equipped with a natural quotient Lip-norm $L_\Lambda$, the pair $(\A_\Lambda, L_\Lambda)$ yields a sequence of finite-dimensional compact quantum metric spaces.

    Recently, in \cite{ES25} this approximation problem has been solved for compact metric groups $G$, however, the Lip-norm defined in that paper is different from the quotient norm and is obtained via the group action. They demonstrated that spectral truncations associated with finite subsets of the unitary dual $\widehat{G}$ converge in the quantum Gromov-Hausdorff metric to $C(G)$. Other formulations of matrix approximations, quantum metric structures driven by length functions \cite{AK26} and fourier truncations under quantum Gromov-Hausdorff distance have also been studied for  non-commutative spaces, compact quantum groups ~\cite{KK25, Kerr03, Rie2023, Rie04} and specific low-dimensional spaces such as the circle \cite{Hek22} and tori \cite{Leim}.

\subsection{The main contributions} 
    In this paper, we extend the theory of spectral truncation beyond group actions ~\cite{Li09, Rie98} to compact metric hypergroups. Hypergroups as defined in \cite{Jewett75} provide a unified framework encompassing group theory, orthogonal polynomials, harmonic analysis and quantum groups. However, hypergroups possess intrinsic structural differences that cause standard group theoretic spectral truncation techniques to fail completely.

    To highlight the novelty and mathematical contribution of our work, let us explicitly contrast our setting with the group case analyzed in \cite{ES25}.

\smallskip
    In the case of a compact topological group $G$, the main mechanism driving quantum Gromov-Hausdorff convergence is the existence of unitary representations. Specifically,
    \begin{enumerate}[label=(\roman*)]
        \item The elements of the group $g \in G$ acts on $L^2(G)$ through unitary translation operators $U_g f(x) = f(g^{-1}x)$.
        \item Unitary actions commute with orthogonal projections onto subrepresentations, preserving both $L^2$-norms and operator norms equivariantly.
        \item State-space transfer maps between $\cS(C(G))$ and $\cS(\A_\Lambda)$ are constructed directly by integrating over unitary shifts $g \mapsto U_g$.
    \end{enumerate}

    When transitioning from compact groups to compact hypergroups, this idea of unitary translation completely breaks down due to the following structural obstructions.

\begin{itemize}[leftmargin=*]
    \item In a hypergroup $X$, the convolution of two Dirac measures $\delta_x * \delta_y$ is generally a probability measure on $X$ with non-trivial support, rather than a single point mass $\delta_{xy}$.
    
    \item Continuous irreducible representations $\pi \in \widehat{X}$, map $x \in X$ to bounded linear operators $\pi(x)$ on a Hilbert space $\H_\pi$. However, $\pi(x)$ are generally contractive or self-adjoint operators, not unitaries.
    
    \item There exists no unitary shift operator $U_x$ on $L^2(X)$ corresponding to translation by $x \in X$. The generalized translation operator $T_x f(y) = \int_X f \, d(\delta_y * \delta_x)$ is a contraction on $L^2(X)$, but strictly non-unitary.
    
    \item The Schur orthogonality relations on a compact hypergroup involve constants $k_\pi \ge d_\pi = \dim \H_\pi$. And, $k_\pi = d_\pi$ holds for all $\pi \in \widehat{X}$ if and only if $X$ is a topological group.
\end{itemize}

\smallskip
   \noindent To bypass this obstruction, we introduce a non-unitary methodology based on positivity-preserving summability weight for a compact hypergroup $X$. Let $\widehat{X}$ be the space of all continuous irreducible representations of $X$ and $\one \in \widehat{X}$ denote the trivial representation which is defined as  \[ \one : \mathcal{M}_b(X) \rightarrow  \C, \qquad \one(\mu) = 1, \;\; \forall \mu \in \mathcal{M}_b(X).\]
     Given $\pi \in \widehat{X}$, a continuous irreducible representation of a compact hypergroup $X$, its trace defines a character $\rchi_\pi : X \to \mathbb C$ given by $\rchi_\pi (x) = \text{tr}(\pi(x)).$

    \begin{defn}[Positivity-Preserving Summability Weights]\label{def:ker_weight}
    Let $\mathcal{F}$ denote the family of finite subsets of $\widehat{X}$ such that $\mathcal F= \{\Lambda\subseteq\widehat X\text{ is finite and }\one \in\Lambda\}$. A family of functions $(w_\Lambda)_{\Lambda \in \mathcal{F}}$, where $w_\Lambda: \widehat{X} \to [0, 1]$ is supported on $\Lambda$, is called a \emph{family of positivity-preserving summability weights} if it satisfies:
\begin{enumerate}
    \item[\emph{(i)}] $w_\Lambda(\one) = 1$ for the trivial representation $\one \in \widehat{X}$ and $\lim_{\Lambda \to \infty} w_\Lambda(\pi) = 1$ for all $\pi \in \widehat{X}$.
    \item[\emph{(ii)}] For every $\Lambda \in \mathcal{F}$ and $e \in X$, the kernel function
    \[
    F_e^\Lambda(y) := \sum_{\pi \in \Lambda} w_\Lambda(\pi) \, k_\pi \rchi_\pi(y)
    \]
    is non-negative everywhere on $X$, i.e., $F_e^\Lambda(y) \ge 0$ for all $y \in X$.
\end{enumerate}
\end{defn} 

    These kernel functions generalize the Fej\'er type summation kernels as defined in \cite[Proposition 8]{Walter21} and \cite{LeSu24, Trav94}. So, instead of relying on unitary group actions to transfer states and bound Lip-norms, we construct positive, order-unit morphisms via non-negative summation kernels $F_e^\Lambda \ge 0$. This guarantees that state-space distances and operator norm truncations can be controlled through positivity preservation and harmonic analysis on hypergroups.

\smallskip
    We now formulate the main theorems proved in this paper.

\begin{theorem}[Quantum Metric Structure] \label{thm:main_1}
    Let $(X, d)$ be a compact metric hypergroup. For each finite subset $\Lambda \in \F$ containing the trivial representation, the compressed space $(\A_\Lambda, L_\Lambda)$ is a finite-dimensional compact quantum metric space.
\end{theorem}

\begin{theorem}[Quantum Gromov-Hausdorff Convergence] \label{thm:main_2}
    Let $(X, d)$ be a compact metric hypergroup with a family of positivity-preserving summability weights $(w_\Lambda)_{\Lambda \in \F}$. Let $(\A, L_\A)$ be the compact quantum metric space of real Lipschitz functions on $X$, and let $(\A_\Lambda, L_\Lambda)$ be its sequence of spectral truncations. Then the sequence $(\A_\Lambda, L_\Lambda)$ converges to $(\A, L_\A)$ in quantum Gromov-Hausdorff metric as $\Lambda \to \infty$
    \begin{equation*}
    \lim_{\Lambda \to \infty} dist_q \Big( (\A_\Lambda, L_\Lambda), (\A, L_\A) \Big) = 0.
    \end{equation*}
\end{theorem}

  As an application of Theorem \ref{thm:main_2}, we consider the compact Jacobi hypergroup (as defined in \cite{BH95} ) $X = [-1, 1]$ equipped with the standard Euclidean metric $d(x,y) = \vert{}x - y\vert{}$ and the normalized Jacobi probability measure
 \begin{equation*}
    d\mu^{(\alpha, \beta)}(t) = c_{\alpha, \beta} (1 - t)^\alpha (1 + t)^\beta dt, \quad \alpha = \beta = \gamma -\frac{1}{2} =\frac{3}{2},
 \end{equation*}
    where $c_{\alpha, \beta} = \frac{\Gamma(\alpha+\beta+2)}{2^{\alpha+\beta+1}\Gamma(\alpha+1)\Gamma(\beta+1)}$. The characters $\widehat{X} \cong \N_0$ are given by normalized Jacobi polynomials $R_n^{(\alpha, \beta)}(t) = \frac{P_n^{(\alpha, \beta)}(t)}{P_n^{(\alpha, \beta)}(1)}$ (see Section \ref{sec:4} for proofs and further details), we explicitly construct the spectral truncations for this setting and prove their quantum Gromov-Hausdorff convergence.

\begin{theorem} \label{thm:main_3} The spectral truncations of the real Lipschitz function space $\text{Lip}([-1,1])$
    \begin{equation*}
    \A_N := P_N Lip([-1, 1]) P_N, \quad P_N = \mathrm{proj}_{\mathrm{span}\{R_0^{(\alpha,\beta)}, \dots, R_N^{(\alpha,\beta)}\}}
    \end{equation*}
    equipped with quotient Lip-norms $L_N$ satisfy
    \begin{equation*}
    \lim_{N \to \infty} dist_q \Big( (\A_N, L_N), (Lip([-1, 1]), L_\A) \Big) = 0.
    \end{equation*}
\end{theorem}

\subsection{Organization of the Paper}

    The structure of the remainder of this paper is organized as follows. In Section \ref{sec:2}, we provide detailed preliminary results on hypergroups, representation theory, order-unit spaces and quantum Gromov-Hausdorff convergence. In Section \ref{sec:3}, we develop the framework for spectral truncations $\A_\Lambda = P_\Lambda \A P_\Lambda$, verify that the quotient seminorm $L_\Lambda$ defines a valid Lip-norm on $\mathcal{A}_\Lambda$ and provide a proof of Theorem \ref{thm:main_1}. In Section \ref{sec:4}, we focus on the compact Jacobi hypergroup defined on $[-1, 1]$, explicitly constructing non-negative Jacobi summability kernels and partially prove Theorem \ref{thm:main_3}. In Section \ref{sec:5}, we develop the necessary tools for the quantum Gromov-Hausdorff convergence and construct the quantum bridge between $(\A, L_\A)$ and $(\A_\Lambda, L_\Lambda)$. Section \ref{sec:6} gives the proof of Theorem \ref{thm:main_2} and Theorem \ref{thm:main_3}.

\section{Preliminaries}\label{sec:2}

\subsection{Hypergroups}The concept of hypergroups was introduced in ~\cite{Marty34} as a generalization of groups by defining the product of two elements to be a set rather than a single element. Subsequently, during the 1970s, the theory of convolution hypergroups in harmonic analysis and their structural centers was developed further ~\cite{Dunkl73, Jewett75, Ross78, Vrem79}. In the following, we recall the standard definition of a hypergroup from ~\cite{BH95}.
		
	\begin{defn}[Hypergroup]\label{def:HG} Let $X$ be a non-empty locally compact Hausdorff space and $\mathcal{M}_b(X)$ be the set of bounded Radon measures on $X$ and
    \[\mathcal{M}_1(X) := \bigl\{\mu \in \mathcal{M}_b(X) : \; \mu \ge 0, \;\mu(X)=1 \bigr\} 
    \]
    denote the set of probability Radon measures on $X$. The triple $(\mathcal{M}_b(X), +, *)$ will be called a hypergroup if the following conditions are satisfied
			\vspace{1mm}			
	\begin{description}
		\item[HG1] The vector space $(\mathcal{M}_b(X), +)$ admits a second binary operation $*$ under which it is an algebra.
			\vspace{1mm}	
		\item[HG2] Given $x,y \in X$, one has $\delta_x * \delta_y \in \mathcal{M}_1(X)$, and $\operatorname{supp}(\delta_x * \delta_y)$ is compact.
			\vspace{1mm}		
		\item[HG3] The mapping $(x,y) \;\mapsto\; \delta_x * \delta_y $ from $X \times X$ into $\mathcal{M}_1(X)$ is continuous.
			\vspace{1mm}			
		\item[HG4] The mapping $ (x,y) \;\mapsto\; \operatorname{supp}(\delta_x * \delta_y)$ from $X \times X$ into $\mathcal{K}(X)$ (the space of compact subsets of $X$) is continuous with respect to the Michael topology on $\mathcal{K}(X)$.
			\vspace{1mm}				
		\item[HG5] There exists a (necessarily unique) element $e \in X$ such that
			\[
			\delta_e * \delta_x = \delta_x * \delta_e = \delta_x
			\quad \text{for all } x \in X.
			\]
						
		\item[HG6] There exists a (necessarily unique) involution, i.e. a homeomorphism 
			\[
			x \mapsto x^{-}
			\]
			of $X$ onto itself with the property $(x^{-})^{-} = x$ for all $x \in X$, such that
			\[
			(\delta_x * \delta_y)^{-} = \delta_{y^{-}} * \delta_{x^{-}}
			\quad \text{for all } x,y \in X,
			\]
			where $\mu^{-}$ denotes the image of $\mu$ under involution $($i.e. $\mu^-(E)=\mu(E^-)$, where $E^- =\{ x^- : x \in E\})$.
			\vspace{1mm}				
		\item[HG7] For $x,y \in X$, one has $e \in \operatorname{supp}(\delta_x * \delta_y)$ if and only if $x = y^{-}$.
	\end{description}
	\end{defn}
For brevity, we will write $X$ for the hypergroup $(\mathcal{M}_b(X), +, *)$.		

\subsection{Representations}Let $\mathcal{H}$ be a Hilbert space and $\mathcal{B}(\mathcal{H})$ be the Banach $*$-algebra of all bounded linear operators on $\mathcal{H}$. We say that a map 
	\[\pi : \mathcal{M}_b(X) \rightarrow \mathcal{B}(\mathcal{H})\] is a continuous representation of $X$ into $\mathcal{H}$ if the following conditions are satisfied 
    
	\begin{enumerate}[label=(\roman*)]
		\item  The mapping $\mu \mapsto \pi(\mu)$ is a $*$-homomorphism.
		\item $\| \pi(\mu)\|  \leq \| \mu \|$ and $\pi({\delta_e}) = I$.
		\item If $a,b \in \mathcal{H}$ then the mapping $\mu \mapsto \langle \pi(\mu) a , b \rangle$ is continuous on $\mathcal{M}_b^+(X)$ with respect to the cone topology.
	\end{enumerate}
		Given a continuous representation $\pi $ as above and $x \in X$, we will write $\pi(x) := \pi({\delta_x})$. Suppose that there exists a Haar measure $\omega$ on $X$ characterized by  
	 	\[
	 	\int_X f d(\delta_x * \omega) = \int_X f d\omega = \int_X f d ( \omega * \delta_x)
	 	\]
	 for all $f \in C(X)$ and $x \in X$. The Hilbert space of square-integrable functions with respect to this measure will be denoted by $L^2(X)$. For $x, y \in X$ and a function $f$ on $X$, we write the integral against the convolution measure $\delta_x * \delta_y$ as $$f(x * y) = \int_X f(z)\, d(\delta_x * \delta_y)(z).$$
        
    Let $\mu \in \mathcal M_b(X)$, a mapping $T_\mu : L^2(X) \to L^2(X)$ can be defined by $T_\mu (f) = \mu * f$ where the convolution $*$ on $\mathcal M_b(X)$ and $L^2(X)$ is defined as \[ (\mu * f)(x) = \int_X f(y^- * x)\, d\mu(y).\]
    Each such $T_\mu$ is a bounded linear operator on $L^2(X)$ and the mapping $\mu \mapsto T_\mu$ from $\mathcal M_b(X)$ to $\mathcal{B}(L^2(X))$ will be called the left-regular representation of $X$. 
Evaluating at a point mass $\mu = \delta_x$ yields the generalized left shift operator. For $f \in C(X)$, 
$$(T_xf)(y)\; := (T_{\delta_x} f)(y) = f(x^- * y) = \int_X f(z)\, d(\delta_{x^-} * \delta_y)(z).$$

Similarly, we can define the right-regular representation of $X$ as a map $\mu \mapsto T^\mu$ where $T^\mu : L^2(X) \to L^2(X)$ is defined as $T^\mu (f) = f*\mu$ and 
\[(f*\mu) (x) = \int_X f(x *y^-)\, d\mu(y).\]
Evaluating at a point mass $\mu = \delta_x$ yields the generalized right shift operator. For $f \in C(X)$,
\[(T^{\,x}f)(y)\; := (T^{\,\delta_x}f)(y) = f(y*x^-)= \int_X f(z)\,d(\delta_y* \delta_{x^-})(z).\]
		
\subsection{Order-unit spaces and quantum Gromov-Hausdorff convergence} Unless stated otherwise, the definitions and framework in this subsection follow from \cite[Section 2]{Rie00}. We will work in the context of order-unit spaces based on the foundational framework developed in \cite{CE77}.
		
	\begin{defn}[Order-unit space]
		An order-unit space is a real ordered vector space $A$ together with an Archimedean order-unit, that is, an element $e \in A$ that satisfies the following
	\begin{enumerate}
		\item[\emph{(i)}] For each $a \in A$ there exists $r \in \mathbb{R}$ such that $a \leq re$; and
		\item[\emph{(ii)}]  If $a \in A$ and $a \leq re$ for all $r \in \mathbb{R}_+$, then $a \leq 0$.
	\end{enumerate}
    \end{defn}
	\noindent A linear map $\varphi: A \to B$ between two order-unit spaces is said to be an order-unit morphism if it preserves the unit and the order.

	\begin{itemize}
		\item Order-unit norm $\|\cdot\|$ on $A$ is defined as 
			\[ \|a\| = inf \{t > 0 : -t \leq a \leq t\}\]
		\item For the order-unit morphism $\varphi$, we have $\|\varphi (a)\| \leq \|a\| $.
	\end{itemize}

		\begin{defn}[State space]
			A state on an order-unit space $A$ is an order-unit morphism $\tau: A \to \mathbb{R}$.
			We denote by $\mathcal{S}(A)$ the set of all states on $A$.
		\end{defn}
		
After defining the state space $\mathcal{S}(A)$ above, our goal is to metrize $\mathcal S(A)$ in analogy with the geometry of the classical metric space, such a metric on $\mathcal S(A)$ is induced by duality via a suitable seminorm termed as \emph{Lip-norm} on the underlying order-unit space $A$.	

	\begin{defn}[Lip-norm]
		Let $A$ be an order-unit space. A Lip-norm on $A$ is a seminorm $L$ on $A$ such that
		\begin{enumerate}[label=(\roman*),ref=(\roman*)]
			\item \label{Lip_i} For $a \in A$ we have $L(a) = 0$ if and only if $a \in \mathbb{R}$; and
			\item \label{Lip_ii} The formula
			\[
			d_L(\sigma, \tau) = \sup \left\{ |\sigma(a) - \tau(a)| : a \in A,\, L(a) \leq 1 \right\}
			\]
			defines a metric on $\mathcal{S}(A)$ which induces the weak$^*$-topology.
		\end{enumerate}
	\end{defn}
\noindent A convenient way to verify the second condition follows combining Proposition 1.6 and Theorem 1.9 of \cite{Rie98}. Specifically, assuming that $(i)$ is true, the condition $(ii)$ is equivalent to the following
		
	\begin{enumerate}
		\item[(a)]  $L$ (considered as a norm on $A/\R$) is dominated by the quotient norm on $A/\R$ relative to $ \| \cdot \|$ and
		\item[(b)]  the set $ \mathcal{B}_1 :=\{a \in A : L(a) \leq 1, a \leq 1\}$ is totally bounded in $A$ for $ \| \cdot \|$.
	\end{enumerate}

\vspace{2mm}
To study the convergence of non-commutative metric structures, Rieffel in \cite{Rie00} introduced a quantum analogue of the classical Gromov-Hausdorff metric ~\cite[Chapter 7]{Burago}, a theory widely generalized to operator metric spaces in \cite{Kerr03, KL09}. This metric measures the proximity between compact quantum metric spaces via their state spaces equipped with Lip-norm metrics.
		
	\begin{defn}\label{def:quantum}
	A compact quantum metric space is a pair $(A, L)$ where $A$ is an order-unit space and $L$ is a Lip-norm on $A$.
			
	A morphism $(A, L_A) \to (B, L_B)$ between compact quantum metric spaces is, by definition, an order-unit morphism $\varphi: A \to B$ such that
		\[
		L_B(\varphi(a)) \leq L_A(a), \quad \text{for all } a \in A.
		\] 
	\end{defn}

    \vspace{2mm}
	For a compact quantum metric space $(A, L)$,  we write $(\mathcal S(A), d_L)$ for the state space $\mathcal S(A)$ equipped with the metric $d_L$. Let $A$ and $B$ be two compact quantum metric spaces, we define $A \oplus B$ to be the direct sum. Then $A \oplus B$ will be an order-unit space and the order-unit is the pair $(e_A, e_B)$. The order-unit norm on $A \oplus B$ is given by
    \[
    \|(a, b)\|_{A \oplus B} = \max \{ \|a\|_A, \|b\|_B \}.
    \]
	The quantum Gromov-Hausdorff distance between two compact quantum metric spaces is defined as following.

    \begin{defn}
        Let $(A, L_A)$ and $(B, L_B)$ be two compact quantum metric spaces. The quantum Gromov-Hausdorff distance between them is defined as 
        \[
        \operatorname{dist}_q(A,B) = \operatorname{inf}\{ \operatorname{dist}_H^{\rho_L}(\mathcal{S}(\A),\mathcal{S}(\B)): L \in \text{Lip}(L_A, L_B)\}
        \]
        where $\text{Lip}(L_A, L_B)$ denote the set of all Lip-norms on $A \oplus B$ which induce $L_A$ and $L_B$; and ${dist}_H^{\rho_L}$ is the Hausdorff distance with respect to metric $\rho_L$.
    \end{defn}

    To compute or estimate this quantum Gromov-Hausdorff distance in practice, one construct the Lip-norms on $A \oplus B$ which induces $L_A$ and $L_B$ using the concept of bridge which was introduced in \cite{Rie00}. A bridge acts as an operator-theoretic link connecting the two distinct quantum metric spaces.

    \begin{defn}
        Let $(A, L_A)$ and $(B, L_B)$ be compact quantum metric spaces. By a \emph{bridge} between $(A, L_A)$ and $(B, L_B)$ we mean a seminorm $N$ on $A \oplus B$ such that
        \begin{enumerate}
             \item[\emph{(i)}] $N$ is continuous for the order-unit norm on $A \oplus B$.
             \item[\emph{(ii)}] $N(e_A, e_B) = 0$ but $N(e_A, 0) \neq 0$.
             \item[\emph{(iii)}] For any $a \in A$ and $\delta > 0$ there is $b \in B$ such that $\operatorname{max}\{L_B(b), \, N(a, b)\} \le L_A(a) + \delta,$
             and similarly for $A$ and $B$ interchanged.
        \end{enumerate}
    \end{defn}

    A bridge allow us to explicitly assemble the individual Lip-norms into a single Lip-norm on $A\oplus B$. The following theorem in \cite{Rie00} formalizes this construction. 

    \begin{thm}\label{thm:bridge}
        Let $N$ be a bridge between compact quantum metric spaces $(A, L_A)$ and $(B, L_B)$. Define $L$ on $A \oplus B$ by
        \[
         L(a, b) = \operatorname{max} \{ L_A(a),\, L_B(b),\, N(a, b)\}.
        \]
        Then $L$ is a Lip-norm which induces $L_A$ and $L_B$. 
	\end{thm}

\section{Spectral truncations}\label{sec:3}

    A compact metric hypergroup is a pair $(X,d)$ where $X$ is a compact hypergroup and $d$ is a distance function on $X$ which induces the topology of $X$.     Using \cite[Theorem 7.2A]{Jewett75}, there exists a unique Haar measure $\omega$ on $X$. 
    
    \vspace{6pt}
	Let $\widehat{X}$ denote the collection of all continuous irreducible representations of a compact hypergroup $X$. For each $\pi \in \widehat{X}$ on a Hilbert space $\mathcal H_\pi$ of dimension $d_\pi$, let $\{\zeta_j\}_{j=1}^{d_\pi}$ be an orthonormal basis for $\mathcal H_\pi$. The matrix elements of $\pi$ are defined by $\pi_{jk}(x) := \langle \pi(x) \zeta_k, \zeta_j \rangle$ where $1\le j,k\leq d_\pi$. The analogue of the Peter-Weyl theorem for hypergroups given in \cite{Vrem79} governs the Fourier decomposition on $L^2(X)$. 

    \begin{thm} \label{thm:peter_weyl}
For any $f \in L^2(X)$, $f$ expands in $L^2(X)$ as
\begin{equation*} 
f = \sum_{\pi \in \widehat{X}} \sum_{j,k=1}^{d_\pi} k_\pi \langle f, \pi_{jk} \rangle \, \pi_{jk},
\end{equation*}
where $k_\pi \ge d_\pi$ is the orthogonality constant satisfying
\begin{equation*} 
\int_X \pi_{jk}(x) \overline{\rho_{rs}(x)} \, d\omega(x) = \begin{cases} \frac{1}{k_\pi}, & \text{if } \pi = \rho, \, j = r, \, k = s, \\ 0, & \text{otherwise.} \end{cases}
\end{equation*}
Moreover, $k_\pi = d_\pi$ for all $\pi \in \widehat{X}$ if and only if $X$ is a topological group.
\end{thm}

Consequently, $L^2(X)$ decomposes into an orthogonal direct sum of finite-dimensional representation subspaces
\begin{equation*}
L^2(X) = \bigoplus_{\pi \in \widehat{X}} \text{Trig}_\pi(X),
\end{equation*}
where $\text{Trig}_\pi(X) = \mathrm{span} \{ \pi_{jk} : 1 \le j,k \le d_\pi \}$. The space $\text{Trig}(X) = \bigoplus  \{ \text{Trig}_\pi(X) : \pi \in \widehat{X} \}$ of trigonometric polynomials is uniformly dense in $C(X)$ for the proof see \cite[Theorem 2.9]{Vrem79}.
    
\medskip
	Let $(X,d)$ be a compact metric hypergroup and $\mathcal A$ denote the algebra of all real-valued Lipschitz functions $f: X \rightarrow \mathbb R$. A function $f$ belongs to $\A$ if there exists a constant $r > 0$ such that $|f(x) - f(y)| \leq r\, d(x,y)$ for all $x,y \in X$. The minimal such constant defines the seminorm on $\A$
        \[ L_\A(f) = \sup_{x \neq y} \frac{|f(x) - f(y)|}{d(x, y)} 
        \]
    As a unital subspace of $C(X)$, the algebra $\mathcal{A}$ inherits the structure of an order-unit space. Moreover, $L_\A$ is actually a Lip-norm on $\mathcal{A}$, so that $(\mathcal{A},L_\A)$ is a compact quantum metric space. An element $f$ of $\mathcal{A}$ acts as a bounded self-adjoint multiplication operator on $L^2(X)$. In other words, $\mathcal{A}$ can also be considered as a unital subspace of the order-unit space $\mathcal{B}(L^2(X))_{sa}$ of all bounded self-adjoint operators on $L^2(X)$. And the order-unit structures on $\mathcal{A}$ induced by the inclusion in $C(X)$ and $\mathcal{B}(L^2(X))_{sa}$ are the same.
    
\subsection{Spectral Truncations of hypergroups} 
    Let $\mathcal{F}$ be the collection of all finite subsets of the dual object $\widehat{X}$. For each $\Lambda \in \mathcal{F}$, we define the finite-dimensional subspace 
		\[
		L^2(X)_\Lambda = \bigoplus_{\pi \in \Lambda} \text{Trig}_\pi(X)
		\] 
		and let $P_\Lambda$ denote the orthogonal projection from $L^2(X)$ onto $L^2(X)_\Lambda$. Because each representation subspace $\text{Trig}_\pi(X)$ has a finite dimension $d_\pi^2$, $P_\Lambda$ is a finite-rank projection.
        
   \smallskip     
    We define the spectral truncation (or compressed space) of $\mathcal A$ associated with $\Lambda$ by
      \[ \mathcal{A}_{\Lambda} = P_{\Lambda} \mathcal{A} P_{\Lambda}. \]
    To study the structural properties of this space, consider the compression map $\Phi_\Lambda : \mathcal{B}(L^2(X))_{\mathrm{sa}} \rightarrow
	\mathcal{B}(L^2(X)_\Lambda)_{\mathrm{sa}}$ defined by
        \[
		\Phi_\Lambda (T) = P_\Lambda T P_\Lambda , \quad \text{for all}\;\  T \in \mathcal{B}(L^2(X))_{\mathrm{sa}}.
		\]
    The map $\Phi_\Lambda$ is an order-unit morphism onto its image $\Phi_\Lambda(\A)=\A_\Lambda$. Under this compression, the projection 
    $P_\Lambda=\Phi_\Lambda(I)$ is an order-unit for $\A_\Lambda$, endowed $\A_\Lambda$ with a structure of a finite-dimensional order-unit vector space.

\medskip
    To analyze the continuity and metric properties of $\Phi_\Lambda$, we must examine the specific norms induced by these order-unit structures $\A$ and $\A_\Lambda$.

\subsection{Order-unit norm equivalence}

    Recall that for a real order-unit space $(A, e)$, the canonical order-unit norm is defined as
        \[
        \|a\|_A = \inf \{ t > 0 : -t e \le a \le t e \}.
        \]
    Depending on the specific order-unit space under consideration, this abstract order-unit norm reduces to standard norms.
\begin{enumerate}
    \item[(i)] For $\A \subset C(X)$: The order-unit is the constant function $1_X$. The order-unit norm on $\A$ coincides with the supremum norm
    \[
    \|g\|_\A = \|g\|_\infty = \sup_{x \in X} |g(x)|.
    \]
    \item[(ii)] For $\mathcal{A}_\Lambda \subset \mathcal{B}(L^2(X)_\Lambda)_{\text{sa}}$: The order-unit is the projection operator $P_\Lambda$. For self-adjoint operators, the order-unit norm is identical to the operator norm
    \[
    \|T\|_{\mathcal{A}_\Lambda} = \|T\|_{\text{op}}.
    \]
    \item[(iii)] For $\A \oplus \mathcal{A}_\Lambda$: The order-unit is the pair $(1_X, P_\Lambda)$. The order-unit norm on $\A \oplus \mathcal{A}_\Lambda$ is given by
    \[
    \|(g, T)\|_{\A \oplus \mathcal{A}_\Lambda} = \max \{ \|g\|_\A, \|T\|_{\mathcal{A}_\Lambda} \} = \max \{ \|g\|_\infty, \|T\|_{\text{op}} \}.
    \]
\end{enumerate}

    For any $g \in \A$, we have that $-\|g\|_\infty \, 1_X \le g \le \|g\|_\infty \, 1_X$. Applying the positive order-unit morphism $\Phi_\Lambda(g) = P_\Lambda M_g P_\Lambda$ gives that $-\|g\|_\infty P_\Lambda \le P_\Lambda M_g P_\Lambda \le \|g\|_\infty P_\Lambda$.
    By the definition of the order-unit norm on $\mathcal{A}_\Lambda$, this implies
        \[
        \|\Phi_\Lambda(g)\|_{\text{op}} \le \|g\|_\infty = \|g\|_\A.
        \]
    Thus, $\Phi_\Lambda$ is a bounded linear map with operator norm $\|\Phi_\Lambda\| \le 1$.

\subsection{To associate a measure with a state on \texorpdfstring{$\mathcal{A}_{\Lambda}$}{A Lambda x}}  
    The association of a measure with a state $\phi \in \mathcal{S}(\mathcal{A}_{\Lambda})$ relies on the Riesz Representation Theorem.
    Given a state $\phi$ on $\mathcal{A}_\Lambda$, we can define a map $\tilde{\phi} : C(X) \to \mathbb{C}$ by first defining it on the space of Lipschitz functions as $\tilde{\phi}(f) = \phi(P_\Lambda M_f P_\Lambda)$ and then extending it to $C(X)$ by using the density of Lipschitz functions with respect to the supremum norm. So, we obtain a positive linear functional on $C(X)$ such that $\varphi({1_X}) = 1$. By abuse of notation, we will denote the map $\tilde{\phi}$ by $\phi$ only.
    
   \medskip
    By the Riesz Representation Theorem, there exists a unique Radon probability measure $\mu_\phi$ on $X$ such that
    $$\varphi(f) = \int_X f(x) \, d\mu_\phi(x) \quad \text{for all } f \in C(X).$$
    
    \medskip
    We say $\mu_\phi$ represents $\phi$ if for every $f \in \A$ we have $\phi(P_\Lambda M_f P_\Lambda) = \int_X f \, d\mu_\phi$. Now, we are in a position to define a seminorm on the space $\mathcal A_\Lambda$.

    \begin{defn}
        We define the quotient seminorm $L_{\Lambda} : \A_\Lambda \to [0, \infty)$ as
        \[
        L_{\Lambda}(T) := \inf \left\{ L_\A(f) : f \in \A \text{ and } \Phi_\Lambda(f) = P_\Lambda M_f P_\Lambda = T \right\}.
        \]
\end{defn}
The following proof gives that $L_\Lambda$ is a Lip-norm on $\A_{\Lambda}$.

    \begin{proof}[Proof of Theorem \ref{thm:main_1}]
    It is easy to see that $\A_\Lambda$ is an order-unit space. Now, we verify that $L_{\Lambda}$ is a seminorm on $\A_\Lambda$. Let $T_1, T_2 \in \A_\Lambda$. 
    
    For any $\varepsilon > 0$, by definition there exist $f_1, f_2 \in \A$ such that $\Phi_\Lambda(f_1) = T_1$, $\Phi_\Lambda(f_2) = T_2$, $L_\A(f_1) \le L_{\Lambda}(T_1) + \frac{\varepsilon}{2}$ and $L_\A(f_2) \le L_{\Lambda}(T_2) + \frac{\varepsilon}{2}$. By linearity $\Phi_\Lambda(f_1 + f_2) = T_1 + T_2$. Hence, 
    \[
    L_{\Lambda}(T_1 + T_2) \le L_\A(f_1 + f_2) \le L_\A(f_1) + L_\A(f_2) \le L_{\Lambda}(T_1) + L_{\Lambda}(T_2) + \varepsilon.
    \]
    Taking $\varepsilon \to 0^+$ establishes $L_{\Lambda}(T_1 + T_2) \le L_{\Lambda}(T_1) + L_{\Lambda}(T_2)$. The other properties are easy to verify.

    Suppose $L_{\Lambda}(T) = 0$. By definition of the infimum, for every integer $n \ge 1$, there exists $f_n \in \A$ such that $\Phi_\Lambda(f_n) = T$ and $L_\A(f_n) < \frac{1}{n}$. Define $c_n := \int_X f_n(y) d\omega(y) \in \R$. For any $x \in X$,
    \[
    |(f_n - c_n 1_X)(x)| = \left| \int_X (f_n(x) - f_n(y)) d\omega(y) \right| \le \int_X |f_n(x) - f_n(y)| d\omega(y)
    \]
    \[
    \le \int_X L_\A(f_n) d(x, y) d\omega(y) \le L_\A(f_n) \text{diam}(X) \int_X d\omega(y) < \frac{\text{diam}(X)}{n}.
    \]
    where $\text{diam}(X)$ denotes the diameter of $X$. Taking the supremum over $x \in X$ yields $\|f_n - c_n 1_X\|_\infty \le \frac{\text{diam}(X)}{n}$. Since $\Phi_\Lambda$ is a unital positive linear map, $\|\Phi_\Lambda(h)\|_{\text{op}} \le \|h\|_\infty$. Applying $\Phi_\Lambda$ gives
    \[
    \|T - c_n P_\Lambda\|_{\text{op}} = \|\Phi_\Lambda(f_n - c_n 1_X)\|_{\text{op}} \le \|f_n - c_n 1_X\|_\infty \le \frac{\text{diam}(X)}{n}.
    \]
    Taking $n \to \infty$ shows that $T = \lim_{n \to \infty} c_n P_\Lambda$. Since $\R P_\Lambda$ is a closed subspace of $\mathcal{A}_\Lambda$, it follows that $T \in \R P_\Lambda$. It is a routine to check that the metric $d_{L_\Lambda}$ induces a weak$^*$-topology because $\A_\Lambda$ is finite-dimensional. This completes the proof.
\end{proof}

\begin{lem}\label{lem:P_morphism}
    The compression map $\Phi_\Lambda : (\A, L_\A) \to (\A_\Lambda, L_{\Lambda})$ is a morphism of quantum metric spaces.
\end{lem}

\begin{proof}
    The map $\Phi_\Lambda(g) = P_\Lambda M_g P_\Lambda$ satisfies $\Phi_\Lambda(1_X) = P_\Lambda$ and is a positive linear map between order-unit spaces. Furthermore, for any $g \in \A$
        \[
        L_{\Lambda}(\Phi_\Lambda(g)) = \inf \left\{ L_\A(f) : f \in \A, \Phi_\Lambda(f) = \Phi_\Lambda(g) \right\}.
        \]
    Since $f = g$ is a valid element in this set, it immediately follows that
        \[
        L_{\Lambda}(\Phi_\Lambda(g)) \le L_\A(g), \quad \forall g \in \A.
        \]
    Thus, $\Phi_\Lambda$ is a valid morphism of quantum metric spaces.
\end{proof}

\section{Construction of summability kernel}\label{sec:4}

Recalling the framework of positivity-preserving summability weights $(w_\Lambda)_{\Lambda \in \mathcal F}$ from Definition \ref{def:ker_weight}, we now construct explicit kernel functions on $X$. For each finite subset $\Lambda \subseteq \widehat{X}$ containing the trivial representation $\one$, the kernel function is defined as
    \[
     F_x^\Lambda(y) := \sum_{\pi \in \Lambda} w_\Lambda(\pi) \, k_\pi \rchi_\pi(y * x^-) = T^{\,x}F_e^\Lambda(y)
    \]
which is non-negative everywhere on $X$. To illustrate the construction of positivity-preserving summability weights in a concrete setting, we will first discuss an example of the compact Jacobi hypergroup on the interval $[-1,1]$.

\vspace{2mm}
Let $X = [-1, 1]$ be equipped with the standard metric $d(x,y) = |x-y|$. The space $(X, d)$ is a compact metric space. 

    Fix real parameters $\alpha \ge \beta \ge -\frac{1}{2}$ with $\alpha > -\frac{1}{2}$. The normalized measure $\mu_{\alpha,\beta}$ on $X$ is given by
        \[
        d\mu^{(\alpha,\beta)}(t) = c_{\alpha, \beta} (1-t)^\alpha (1+t)^\beta \, dt,
        \]
    where the normalization constant $c_{\alpha, \beta}$ is defined as 
        \[
        c_{\alpha, \beta} = 2^{-\alpha-\beta-1} \frac{\Gamma(\alpha+\beta+2)}{\Gamma(\alpha+1)\Gamma(\beta+1)}
        \]
    chosen such that $\mu^{(\alpha,\beta)}(X) = \int_{-1}^1 d\mu^{(\alpha,\beta)}(t) = 1$.
    For $ \alpha = \beta =\gamma -1/2$, the measure $\mu^{(\alpha, \beta)}$ will be denoted by $\mu^{(\gamma)}$ takes the form
        \[
        d\mu^{(\gamma)}=c_\gamma(1-t^2)^{\gamma-1/2}dt \quad \text{where} \quad c_\gamma = \frac{1}{\sqrt{\pi}}\frac{\Gamma(\gamma+1)}{\Gamma(\gamma+1/2)}
        \]
    is the normalization constant that makes $\mu^{(\gamma)}$ a probability measure. Our goal in the following subsections is to equip $X=[-1,1]$ with a suitable convolution structure so that $X$ becomes a compact commutative hypergroup. 

\subsection{Normalized Jacobi Polynomials}
    The standard Jacobi polynomials $P_n^{(\alpha,\beta)}(x)$ of degree $n \in \mathbb{N}_0$ can be defined via Rodrigues' formula
    \[
    P_n^{\alpha, \beta}(x)=\frac{(-1)^n}{2^n n!}(1-x)^{-\alpha}(1+x)^{-\beta} \,\frac{d^n}{dx^n} \bigl[ (1-x)^{n+\alpha}(1+x)^{n+\beta} \bigr]
    \]
    and are orthogonal on $[-1,1]$ with respect to $(1-x)^\alpha (1+x)^\beta dx$ according to the classical orthogonality theory \cite{Szego}. Since $P_n^{(\alpha,\beta)}(1) = \binom{n+\alpha}{n} = \frac{\Gamma(n+\alpha+1)}{n!\Gamma(\alpha+1)}\neq 0$, we define the normalized Jacobi polynomials $R_n^{(\alpha,\beta)}(x)$ by
        \[
        R_n^{(\alpha,\beta)}(x) = \frac{P_n^{(\alpha,\beta)}(x)}{P_n^{(\alpha,\beta)}(1)},
        \]
    we have $R_n^{(\alpha,\beta)}(1) = 1$ for all $n \in \mathbb{N}_0$. We will simply write $P_n^{(\gamma)}$ and $R_n^{(\gamma)}$ for $P_n^{(\gamma-1/2,\, \gamma-1/2)}$ and $R_n^{(\gamma-1/2,\, \gamma-1/2)}$, respectively. The set $\{P_n^{(\gamma)} \colon n \in \N_0 \}$ forms an orthogonal basis of $L^2(X, d\mu^{(\gamma)})$.

\subsection{Hypergroup Convolution}
    For any $x, y \in [-1, 1]$, there exists an explicit probability $\mu_{x,y}$ supported on $[-1,1]$ such that
        \[
        R_n^{(\gamma)}(x) R_n^{(\gamma)}(y) = \int_{-1}^1 R_n^{(\gamma)}(z) \, d\mu_{x,y}(z).
        \]
   This is called Gegenbauer's identity \cite{Gegen75}, which goes back to 1875. It allows us to define the convolution of two point measures $\delta_x * \delta_y$ as
        \[
        d(\delta_x * \delta_y)(z) =  d\mu_{x,y}(z).
        \]
    By construction, $\delta_x * \delta_y \in \mathcal{M}_1([-1,1])$ is a probability measure and is explicitly defined as
        \[
        d(\delta_x * \delta_y)(z) = \int_{-1}^1 \delta_{xy+s\sqrt{1-x^2}\sqrt{1-y^2}}(z)d\mu^{(\gamma-1/2)}(s).
        \]
    Hence, the support of the measure $\delta_x * \delta_y$ is a compact set $[xy-\sqrt{1-x^2}\sqrt{1-y^2}, xy+\sqrt{1-x^2}\sqrt{1-y^2}]$. By verifying all the axioms of a hypergroup, we get the following proposition.
\begin{prop}\label{prop:jacobi_hg}
    The space $\left(\, [-1,1], \,*\right)$ forms a compact commutative hypergroup where
    \begin{enumerate}
        \item[\emph{(i)}] Identity element $e = 1\; \colon \;\delta_1 * \delta_x = \delta_x$ for all $x \in [-1,1]$.
        \item[\emph{(ii)}] Involution $x^- = x \; \colon$ the identity map on $[-1,1]$.
    \end{enumerate}
\end{prop}

\subsection{Irreducible Representations and Characters}
    For a compact commutative hypergroup $X$, every continuous irreducible representation $\pi$ is $1$ dimensional. Consequently, the character $\rchi_\pi(x) = \operatorname{tr}(\pi(x))$ reduces to $\pi(x)$ itself.

\begin{thm}[Derivation of Character $\rchi_n$]\label{thm:charact_Rn}
    Let $X= (\,[-1,1], *)$ be a compact commutative hypergroup as defined above then the characters are indexed by $n \in \mathbb{N}_0$ and given by
        \[
        \rchi_n(x) = R_n^{(\gamma)}(x).
        \]
\end{thm}

\begin{proof}
    By definition, a continuous representation of a hypergroup $X$ satisfies $\pi({\delta_x * \delta_y}) = \pi(x) \pi(y)$. Let $n \in \N$, so for a representation $\pi_n: \mathcal M_b([-1,1]) \to \mathbb{C}$, we have
        \[
        \int_{-1}^1 \pi_n(z) d(\delta_x * \delta_y)(z) = \pi_n(x) \pi_n(y).
        \]
    Substituting $d(\delta_x * \delta_y)(z) = d\mu_{x,y}(z)$, this requirement becomes
        \[
        \int_{-1}^1 \pi_n(z) d\mu_{x,y}(z) = \pi_n(x) \pi_n(y).
        \]
    By Gasper's linearization formula, $R_n^{(\gamma)}$ satisfies this exact multiplicative identity (see \cite{GG71, GG72}\,). Furthermore
        \[
        \rchi_n(1) = \operatorname{tr}(\pi_n(1)) = \pi_n(1) = R_n^{(\gamma)}(1) = 1,
        \]
    which matches the requirement that $\rchi_n(e) = 1$ for the identity $e = 1$. Since Jacobi polynomials form an orthogonal basis, so there will not exist any other non-zero character.
\end{proof}

\subsection{Plancherel/Schur Orthogonality Weights}\sloppy
    By the orthogonality of Jacobi polynomials (see \cite[Chapter 4]{Szego}), the weight $k_n$ corresponding to the representation $\pi_n$ is
        \begin{align*}
        k_n &=  \frac{1}{\int_{-1}^1 |R_n^{(\alpha,\beta)}(x)|^2 d\omega(x)} \\
          &=  \frac{(2n+\alpha+\beta+1)\Gamma(n+\alpha+\beta+1)\Gamma(n+\alpha+1)\Gamma(\alpha+1)\Gamma(\beta+1)}{n! \, \Gamma(n+\beta+1) \Gamma(\alpha+1)^2 \Gamma(\alpha+\beta+2)}.
        \end{align*}
    For $n = 0$ we have $R_0^{(\alpha,\beta)}(x) = 1$ and $k_0 = 1$.

\begin{thm}\label{thm:example}
    Let $X=([-1,1], *)$ be a compact commutative hypergroup for $\alpha= \beta = \gamma -1/2 =3/2$ and let $R_n(t) := R_n^{(\gamma)}(t)$ be a sequence of the normalized Jacobi polynomials. Consider $\mathcal{F}$ to be the family of finite sets $\Lambda_N = \{0, 1, \dots, N\} \subset \widehat{X}$. For $k =5$, define the order-$5$ Ces\`aro weights $w_N^5(n)$ supported on $\Lambda_N$ by
        \[
        w_N^5(n) = \frac{A_{N-n}^5}{A_N^5}, \quad 0 \le n \le N, \quad \text{where } A_m^5 = \binom{m+5}{m} = \frac{\Gamma(m+5+1)}{m!\Gamma(5+1)}.
        \]
    Then $(w_N^5)_{N \ge 0}$ is a family of positivity preserving summability weights. 
\end{thm}

\begin{proof} 
    For $\alpha= \beta = 3/2,\, \gamma=2$ and $k=5$, by easy computations we get
        \[
        k_nR_n^{(\gamma)}
        = \frac{\Gamma(5/2)}{\Gamma(5)} (2n+4) \frac{\Gamma(n+4)}{\Gamma(n+5/2)} P_n^{(3/2, 3/2)}(y)
        \]
    To show that $F_1^{\Lambda_N}(y) = \sum_{n=0}^N \frac{A_{N-n}^5}{A_N^5} k_n R_n^{(\gamma)}(y)$ is a non-negative it is enough to show that 
        \[
        B_N(y) = \sum_{n=0}^{N} A_{N-n}^5 k_n R_n(y)
        \]
    is a non-negative function. Using the relation between Jacobi and Gegenbauer (ultraspherical) polynomials given in \cite{Szego}, which is defined by $ P_n^{(\lambda - 1/2, \lambda - 1/2)}(y) = \frac{(\lambda + 1/2)_n}{(2\lambda)_n} C_n^\lambda(y)$, we get
        \[
        P_n^{(3/2, 3/2)}(y) = \frac{(5/2)_n}{(4)_n} C_n^2(y) = \frac{\Gamma(n+5/2)}{\Gamma(5/2)} \frac{\Gamma(4)}{\Gamma(n+4)} C_n^2(y)
        \]
        Hence $2k_n R_n(y) = (n+2) C_n^2(y)$. Now consider the generating function for Gegenbauer polynomials developed in \cite{Wat33},
        \[
        \sum_{n=0}^{\infty} C_n^2(y) r^n = \frac{1}{(1 - 2yr + r^2)^2} = \frac{1}{D(r,y)^2}
        \]
    where $D(r,y) = 1 - 2yr + r^2$. Differentiating with respect to $r$ on both sides, we get $r \frac{\partial}{\partial r} D^{-2} = 4r(y-r) D^{-3}$. Hence,
        \[
        \sum_{n=0}^{\infty} (n+2) C_n^2(y) r^n = r \frac{\partial}{\partial r} D^{-2} + 2 D^{-2}= \frac{4r(y-r) + 2D}{D^3}
        \]
    This implies that
        \[
        \sum_{n=0}^{\infty} k_n R_n(y) r^n = \frac{1}{2} \sum_{n=0}^{\infty} (n+2) C_n^2(y) r^n = \frac{1-r^2}{D^3}
        \]
    Now, considering the generating function for $B_N$, which can be systematically handled using classical generating function expansions for Jacobi polynomials \cite{B51},
        \[
        \sum_{N=0}^{\infty} B_N(y) r^N = \sum_{N=0}^{\infty} \sum_{n=0}^{N} A_{N-n}^5 k_n R_n(y) r^n r^{N-n}.
        \]
    Let $N-n = j, \quad 0 \le n \le N \implies 0 \le N-n \le N$. So, using Cauchy product
        \begin{align*}
        \sum_{N=0}^{\infty} B_N(y) r^N &= \left( \sum_{j=0}^{\infty} A_j^5 r^j \right) \left( \sum_{n=0}^{\infty} k_n R_n(y) r^n \right)= \frac{1}{(1-r)^6} \frac{1-r^2}{D^3}\\
        &= \frac{1+r}{(1-r)^5 (1 - 2yr + r^2)^3}\\
        &= \underbrace{\left( \frac{1}{(1-r)^2 (1 - 2yr + r^2)} \right)^2}_{H(r,y)^2} \underbrace{\frac{1+r}{(1-r) (1 - 2yr + r^2)}}_{Q(r,y)}.
        \end{align*}
    It can be easily proved that for $y = \text{cos} \,\theta \; \text{and}\;\theta \in (0, \pi]$
        \[
        Q(r, \cos\theta) = \sum_{n=0}^{\infty} \left( \frac{\sin((n+1)\theta/2)}{\sin(\theta/2)} \right)^2 r^n.
        \]
    We can extend by continuity for $\theta = 0$. So,
        \[
        Q(r, \cos\theta) = \sum_{n=0}^{\infty} q_n(\theta) r^n \quad \text{where } q_n(\theta) \ge 0.
        \]
    And
        \begin{align*}
        H(r, y) &= \frac{Q(r, y)}{1 - r^2} = Q(r, y) \left( \frac{1}{1 - r^2} \right)\end{align*}
    will give that    
        \begin{align*}
        H(r, \cos\theta) &= \left( \sum_{n=0}^{\infty} q_n(\theta) r^n \right) \left( \sum_{j=0}^{\infty} r^{2j} \right) = \sum_{N=0}^{\infty} \left[ \sum_{j=0}^{\lfloor N/2 \rfloor} q_{N-2j}(\theta) \right] r^N
        \end{align*}
    denote $h_N(\cos\theta)= \sum_{j=0}^{\lfloor N/2 \rfloor} q_{N-2j}(\theta) $. Every term in this sum is non-negative, so $h_N(y) \ge 0$, giving deep positivity properties inherent to Markov-type sequences for orthogonal polynomials \cite{CGL11} and writing $H(r, y) = \sum_{a=0}^{\infty} h_a r^a$ and $Q(r, y) = \sum_{b=0}^{\infty} q_b r^b$ with $h_a \ge 0$ and $q_b \ge 0$. Then by comparing coefficients of the Cauchy product
        \begin{align*}
            B_N(y) = \sum_{\substack{a+b+c=N \\ a,b,c \ge 0}} h_a(y) h_b(y) q_c(y) \ge 0 \quad \forall N \quad \forall y \in [-1, 1].
        \end{align*}
    Since $A_N^5 > 0$, we finally obtained that
        \[
        F_1^{\Lambda_N}(y) = \frac{1}{A_N^5} \sum_{n=0}^{N} A_{N-n}^5 k_n R_n(y) \ge 0, \quad \forall N \quad \forall y \in [-1, 1].
        \]
    Clearly, $w_N^5(0) = A_N^5/ A_N^5 =1$. Let $n\in \N_0$ be fixed, then 
        \[ \lim_{N \to \infty} w_N^5(n)= \lim_{N \to \infty} \frac{\Gamma(N-n+5+1)\Gamma(N+1)}{\Gamma(N-n+1)\Gamma(N+5+1)}= \lim_{N \to \infty} \prod\limits_{j=0}^{n-1} \frac{N-j}{N-5-j} =1.
        \]
This completes the proof.
\end{proof}

\begin{rem}
    The computations above are carried out for the specific case $\alpha=\beta=3/2, \gamma =2$ and $k=5$, one expects an analogous family of $k$-th order Ces\`aro weights,
\[
w_{N}^{k}(n) = \frac{A_{N-n}^{k}}{A_{N}^{k}}, \qquad 0 \le n \le N, \qquad A_{m}^{k} = \binom{m+k}{m} = \frac{\Gamma(m+k+1)}{m!\,\Gamma(k+1)},
\]
to remain valid more generally for $\alpha = \beta = \gamma - \frac{1}{2}$ with $\alpha > 0$ under an appropriate order threshold such as $k \ge 2\alpha + 1$. A full proof in this general regime would require a separate positivity analysis of the corresponding kernel and generating-function expansion. 
\end{rem}

\section{Approximations and Quantum Bridges}\label{sec:5}

    The character $\rchi_\pi \in \text{Trig}_\pi (X)$, the kernel $F^{\Lambda}_x$ (as a linear combination of such characters)
     \[
     F_x^\Lambda(y) := \sum_{\pi \in \Lambda} w_\Lambda(\pi) \, k_\pi \rchi_\pi(y * x^-) = T^{\,x}F_e^\Lambda(y)
    \]
    belongs to the space $\bigoplus_{\pi \in \Lambda} \text{Trig}_\pi (X)$. Consequently, $P_\Lambda F^{\Lambda}_x= F^{\Lambda}_x.$

\begin{thm}
    Let $X$ be a compact hypergroup with normalized Haar measure $\omega$. For any non-trivial irreducible representation $\pi \neq \one$,
        \[
        \int_X \rchi_\pi(y * x^-) \, d\omega(y) = 0.
        \]
    Consequently, for the kernel $F_x^\Lambda(z) = \sum_{\pi \in \Lambda} w_\Lambda(\pi) k_\pi \rchi_\pi(z * x^-)$ we have,
        \[
        \int_X F_x^\Lambda(z) \, d\omega(z) = 1.
        \]
\end{thm}

\begin{proof}
    By the invariance of the normalized Haar measure $\omega$, translation by $x^-$ leaves the integral over $X$ invariant
        \[
        \int_X \rchi_\pi(y * x^-) \, d\omega(y) = \int_X \rchi_\pi(y) \, d\omega(y).
        \]
    For irreducible representations \(\pi,\sigma\in\widehat X\), by Schur orthogonality on compact hypergroups their matrix coefficients satisfy
        \begin{equation}\label{eq;schur}
        \int_X \pi_{ij}(y)\,\overline{\sigma_{kl}(y)}\,d\omega(y)=\frac{1}{k_\pi}\delta_{\pi\sigma} \delta_{ik}\delta_{jl}. 
        \end{equation}
    For the trivial representation $\one$, we have $\rchi_{\one}(y)=1.$
    Applying ~\eqref{eq;schur} to the unique matrix coefficient of the trivial representation gives
        \[1=\int_X |1|^2\,d\omega=\frac1{k_\one},
        \]
    because $\omega(X)=1$. Hence $k_\one=1.$ 
   
    Now, let $\pi\neq \one$. Since $\rchi_\pi(y)=\sum_{i=1}^{d_\pi}\pi_{ii}(y),$ we obtain
        \[
        \int_X\rchi_\pi(y)\,d\omega(y)=\sum_{i=1}^{d_\pi}
        \int_X \pi_{ii}(y)\, \overline{\one_{11}(y)}
        \,d\omega(y).
        \]   
    Since $\pi$ is not equivalent to $\one$, every integral on the right-hand side vanishes by ~\eqref{eq;schur}, which yields $\int_X \rchi_\pi(y * x^-)\, d_\omega(x) = 0$. Substituting this result into the integral of $F_x^\Lambda(z)$. So we get the following,
    \begin{align*}
        \int_X F_x^\Lambda(z)  d\omega(z ) &= \int_X \left( \sum_{\pi \in \Lambda} w_\Lambda(\pi) k_\pi \rchi_\pi(z * x^-) \right) d\omega(z) \\
        &= \sum_{\pi \in \Lambda} w_\Lambda(\pi) k_\pi \int_X \rchi_\pi(z * x^-)  d\omega(z) =w_\Lambda(\one) \cdot k_\one \cdot 1 =  1.
    \end{align*}
    This proves that for all $x \in X$, $\int_X F_x^\Lambda(z) \, d\omega(z)=1$.
    \end{proof}

We utilize the truncated approximation kernels $F_x^\Lambda$ in Definition \ref{def:ker_weight} along with the above Theorem, to construct a canonical family of positive states $\omega_x \in \mathcal S(\A_\Lambda)$ and their corresponding Radon probability measures $\mu_x^\Lambda$ on the compact hypergroup $X$.

\subsection{To associate a state with each element of a compact hypergroup}
    For $x \in X$, define the function $\omega_x :  \mathcal{A}_\Lambda \to \R$ by
        \[
        \omega_x(P_\Lambda M_f P_\Lambda) = \langle P_\Lambda M_f P_\Lambda , F^{\Lambda}_x \rangle  := \int_X f(z) F_x^\Lambda(z) \, d\omega(z).
        \]
        
    The above map is inspired by the approach in \cite{Walter21}. Since $F_x^\Lambda \ge 0$ and $\int_X F_x^{\Lambda}(z)\, d\omega(z) = 1$, so $\omega_x$ is a positive linear functional satisfying $\omega_x(P_\Lambda) = 1$ and thus $\omega_x \in \mathcal{S}(\mathcal{A}_\Lambda)$. The unique Radon probability measure denoted as $\mu_x^\Lambda$ representing the state $\omega_x$ is given by
        \[ d\mu^{\Lambda}_x(z) = F_x^\Lambda(z) \, dw(z).
        \]
    Thus, $\omega_x(P_\Lambda M_f P_\Lambda) = \int_X f(z) \, d\mu_x^\Lambda(z).$    
\medskip
    Now, we analyze the localization properties of these measures, proving uniform mass concentration around $x$ and showing that $\mu_x^\Lambda \rightarrow \delta_x$ in the weak$^*$-topology as $\Lambda \to \infty$.

    \medskip
\begin{lem}\label{lem:mu_ineq}
    Let $\mu_x^\Lambda$ be the measure with density $F_x^\Lambda(y) = (T^{\,x} F_e^\Lambda)(y)$ and $\varepsilon > 0$ be given. Then
        \[
        \mu_x^\Lambda(X \setminus B_\epsilon(x)) = \int_X F_e^\Lambda(z) \cdot (\delta_z * \delta_x)(X \setminus B_\epsilon(x)) \, d\omega(z).
        \]
\end{lem}

\begin{proof}
    Let $E = X \setminus B_\epsilon(x)$. The measure $\mu_x^\Lambda(E)$ is given by
        \[
        \mu_x^\Lambda(E) = \int_E F_x^\Lambda(y) \, d\omega(y) = \int_X 1_E(y) (T^{\,x} F_e^\Lambda)(y) \, d\omega(y).
        \]
    In any compact hypergroup $X$ with Haar measure $\omega$, the generalized translation operators $T_x$ and $T^{\,x}$ are $L^2(X, \omega)$ adjoints and using \cite[Theorem 5.1 D]{Jewett75}, we have
    \[
    \int_X f(y) (T^{\,x} g)(y) \, d\omega(y) = \int_X (T^{\,x^-} f)(y) g(y) \, d\omega(y).
    \]
    Setting $f = 1_E$ and $g = F_e^\Lambda$ we get 
         \[
        \int_X 1_E(y) (T^{\,x} F_e^\Lambda)(y) \, d\omega(y) = \int_X (T^{\,x^-} 1_E)(z) F_e^\Lambda(z) \, d\omega(z).
        \]
    By the definition of $T^{\,x^-}$,
        \[
        (T^{\,x^-} 1_E)(z) = \int_X 1_E(y) \, d(\delta_z * \delta_x)(y) = (\delta_z * \delta_x)(E).
        \]
    Substituting $E = X \setminus B_\epsilon(x)$ gives the required equality.
\end{proof}

\begin{thm}[Uniform Mass Concentration] 
    Let $(X, d)$ be a compact metric hypergroup. For every $\varepsilon > 0$, there exists $\delta > 0$ (independent of $x$) such that
        \[
        \sup_{x \in X} \mu_x^\Lambda\big(X \setminus B_\varepsilon(x)\big) \le \mu_e^\Lambda\big(X \setminus B_\delta(e)\big).
        \]
\end{thm}  

\begin{proof}
    By Axiom \textbf{HG4} in Definition \ref{def:HG}, the support map $(u, x) \mapsto \text{supp}(\delta_u * \delta_x)$ is continuous from $X \times X$ to the space of compact subsets $\mathcal{K}(X)$. At $u = e$, $\text{supp}(\delta_e * \delta_x) = \{x\} \subset B_\varepsilon(x)$. By continuity, for each $x \in X$, there exist open neighborhoods $W_x(e)$ of $e$ and $N(x)$ of $x$ such that
        \[
        \text{supp}(\delta_u * \delta_{x'}) \subseteq B_\varepsilon(x') \quad \forall u \in W_x(e), \, \forall x' \in N(x).
        \]
    By compactness of $X$, choose a finite subcover $\{N(x_1), \dots, N(x_m)\}$ of $X$. Set $W(e) = \bigcap_{j=1}^m W_{x_j}(e)$, which is an open neighborhood of $e$. Thus, $W(e)$ contains an open ball $B_\delta(e)$ for some $\delta > 0$, resulting in
        \[
        \text{supp}(\delta_u * \delta_x) \subseteq B_\varepsilon(x) \quad \forall x \in X, \, \forall u \in B_\delta(e).
        \]
    By hypergroup translation duality, $F_x^\Lambda(y) = (T^{\,x} F_e^\Lambda)(y)$. Therefore, using Lemma ~\ref{lem:mu_ineq},
        \[
        \mu_x^\Lambda\big(X \setminus B_\varepsilon(x)\big) = \int_{X \setminus B_\varepsilon(x)} (T^{\,x} F_e^\Lambda)(y) \, d\omega(y) = \int_X F_e^\Lambda(u)  (\delta_u * \delta_x)\big(X \setminus B_\varepsilon(x)\big)  d\omega(u).
        \]
    Splitting the integral over $u \in B_\delta(e)$ (where $(\delta_u * \delta_x)(X \setminus B_\varepsilon(x)) = 0$) and $u \in X \setminus B_\delta(e)$ (where $(\delta_u * \delta_x)(X \setminus B_\varepsilon(x)) \le 1$), we obtain
        \[
        \mu_x^\Lambda\big(X \setminus B_\varepsilon(x)\big) \le \int_{X \setminus B_\delta(e)} F_e^\Lambda(u) \, d\omega(u) = \mu_e^\Lambda\big(X \setminus B_\delta(e)\big).
        \]
    Taking the supremum over $x \in X$ completes the proof.
\end{proof}

\begin{lem}\label{lem:pi(e)}
    Let $p_\pi\in \text{Trig}_\pi(X)$ and $\sigma\in\widehat X$. Then
    \begin{equation*} \int_X p_\pi(y)\, k_\sigma\,    \overline{\rchi_\sigma(y)} \,d\omega(y)=\begin{cases}
        p_\pi(e),&\sigma=\pi,\\[2mm]
        0,&\sigma\neq\pi.
        \end{cases}
    \end{equation*}
\end{lem}
 
\begin{proof}
   Let $p_\pi(y)=\sum_{i,j=1}^{d_\pi}c_{ij}\pi_{ij}(y)$ and $\rchi_\sigma(y)=\sum_{k=1}^{d_\sigma}\sigma_{kk}(y)$. Therefore
        \[\begin{aligned}\int_Xp_\pi(y)\,k_\sigma\,\overline{\rchi_\sigma(y)}\,d\omega(y)&=k_\sigma\sum_{i,j=1}^{d_\pi}\sum_{k=1}^{d_\sigma}c_{ij}\int_X \pi_{ij}(y)\overline{\sigma_{kk}(y)} \,d\omega(y).
        \end{aligned}
        \]
    If $\sigma\neq\pi$, every integral vanishes by Schur orthogonality. If \(\sigma=\pi\), then
        \[\begin{aligned}
        \int_Xp_\pi(y)\,k_\pi\,\overline{\rchi_\pi(y)} \,d\omega(y)&=k_\pi\sum_{i,j,k}c_{ij} \frac1{k_\pi}\delta_{ik}\delta_{jk} =\sum_{i=1}^{d_\pi} c_{ii}.
        \end{aligned}
        \]
    Since $\pi_{ij}(e)=\delta_{ij},$ we have $p_\pi(e)=\sum_i c_{ii}.$
\end{proof}

\smallskip
\begin{thm}\label{thm:delta_x}
    The sequence of measures $d\mu_e^\Lambda(y) = F_e^\Lambda(y) \, d\omega(y)$ converges in weak$^*$-topology to $\delta_e$ as $\Lambda \to \infty$.
\end{thm}

\begin{proof}
     By Schur orthogonality, $\mu_e^\Lambda(X) = \int_X F_e^\Lambda(y) \,d\omega(y) = w_\Lambda(\one) k_\one = 1$. Any $P \in \text{Trig}(X)$ is a finite linear combination of the form $P(y) = \sum_{\pi \in F} p_\pi(y)$ with $F \subset \widehat{X}$ finite and $p_\pi \in \text{Trig}_\pi(X)$. Integrating $P$ with $d\mu_e^\Lambda$ gives
        \[
        \int_X P(y) \, d\mu_e^\Lambda(y) = \sum_{\pi \in F \cap \Lambda} w_\Lambda(\pi) p_\pi(e).
        \]
    For sufficiently large $\Lambda$, $F \subseteq \Lambda$. Taking the limit $\Lambda \to \infty$ (where $w_\Lambda(\pi) \to 1$) and using Lemma ~\ref{lem:pi(e)}
        \[
        \lim_{\Lambda \to \infty} \int_X P(y) \, d\mu_e^\Lambda(y) = \sum_{\pi \in F} 1 \cdot p_\pi(e) = P(e).
        \]
    By the Peter-Weyl Theorem \ref{thm:peter_weyl} for hypergroups, we have that $\text{Trig}(X)$ is dense in $C(X)$ with respect to the sup norm. Given $g \in C(X)$ and $\varepsilon > 0$, choose $P \in \text{Trig}(X)$ such that $\|g - P\|_\infty < \frac{\varepsilon}{3}$, and let $\Lambda_0$ be such that $\left|\int P \, d\mu_e^\Lambda - P(e)\right| < \frac{\varepsilon}{3}$ for all $\Lambda \ge \Lambda_0$. Then
        \[
        \left| \int_X g \, d\mu_e^\Lambda - g(e) \right| \le \int_X |g - P| \, d\mu_e^\Lambda + \left| \int_X P \, d\mu_e^\Lambda - P(e) \right| + |P(e) - g(e)| < \frac{\varepsilon}{3} + \frac{\varepsilon}{3} + \frac{\varepsilon}{3} = \varepsilon.
        \]
    Hence $\mu_e^\Lambda \xrightarrow{w^*} \delta_e$.
\end{proof}

Having established the weak$^*$-convergence of the approximation measures, we now construct explicit finite-dimensional approximations of the algebra $\A$ and prove that they form a valid bridge in the sense of Rieffel's quantum metric space framework \cite{Rie00}.
\smallskip
\subsection{Approximation maps and quantum bridges}

    To show that the sequence of quantum metric spaces $(\mathcal{A}_\Lambda, L_\Lambda)$ converges to $(\mathcal{A}, L_\A)$ in the quantum Gromov-Hausdorff sense, we establish that the maps $\Phi_\Lambda: \A \to \mathcal{A}_\Lambda$ and $\sigma_\Lambda: \mathcal{A}_\Lambda \to \A$ defined by
    \[
    \Phi_\Lambda(f) = P_\Lambda M_f P_\Lambda \qquad \text{and} \qquad \sigma_\Lambda(P_\Lambda M_f P_\Lambda)(x) = \omega_x(P_\Lambda M_f P_\Lambda) = \int_X f(z) \, d\mu_x^\Lambda(z) 
    \]
    are approximate inverses whose error is bounded by the respective Lip-norms.

\begin{thm}\label{thm:comp_approx}
    Let $\kappa_\Lambda = \sup_{x \in X} \int_X d(x, z) \, d\mu_x^\Lambda(z)$. Then for all $f \in \A$ and $T \in \mathcal{A}_\Lambda$
\begin{enumerate}
    \item[\emph{(i)}] $\| \sigma_\Lambda(\Phi_\Lambda(f)) - f \|_\infty \leq \kappa_\Lambda \, L_\A(f)$
    \item[\emph{(ii)}] $\| \Phi_\Lambda(\sigma_\Lambda(T)) - T \|_{\text{op}} \leq \kappa_\Lambda \, L_\Lambda(T).$
\end{enumerate}
    Furthermore, we have $\kappa_\Lambda \to 0$ as $\Lambda \to \infty$.
\end{thm}

\begin{proof}
     (i) Let $f \in \A$. By the definition of $\Phi_\Lambda$ and $\sigma_\Lambda$, for any $x \in X$
        \[
        \sigma_\Lambda(\Phi_\Lambda(f))(x) = \omega_x(P_\Lambda M_f P_\Lambda) = \int_X f(z) \, d\mu_x^\Lambda(z).
        \]
 
    Since $\mu_x^\Lambda$ is a probability measure ($\int_X d\mu_x^\Lambda(z) = 1$), we have
        \[
        |\sigma_\Lambda(\Phi_\Lambda(f))(x) - f(x)| = \left| \int_X f(z) \, d\mu_x^\Lambda(z) - f(x) \int_X \, d\mu_x^\Lambda(z) \right|
        \]
        \[
        = \left| \int_X (f(z) - f(x)) \, d\mu_x^\Lambda(z) \right| \le \int_X |f(z) - f(x)| \, d\mu_x^\Lambda(z).
        \]
    Applying the Lipschitz property $|f(z) - f(x)| \le L_\A(f) d(x, z)$,
        \[
        |\sigma_\Lambda(\Phi_\Lambda(f))(x) - f(x)| \le L_\A(f) \int_X d(x, z) \, d\mu_x^\Lambda(z) \le \kappa_\Lambda L_\A(f).
        \]
    Taking the supremum over all $x \in X$ gives
        \[
        \|\sigma_\Lambda(\Phi_\Lambda(f)) - f\|_\infty \le \kappa_\Lambda L_\A(f).
        \]

    (ii)  Let $T \in \A_\Lambda$. By definition of the Lip-norm $L_{\Lambda}(T) = \inf \{ L_\A(h) : h \in \A, \Phi_\Lambda(h) = T \}$, for any $\varepsilon > 0$ there exists a function $f_\varepsilon \in A$ such that
        $\Phi_\Lambda(f_\varepsilon) = T $ and $ L_\A(f_\varepsilon) \le L_{\Lambda}(T) + \varepsilon. $ Substituting $T = \Phi_\Lambda(f_\varepsilon)$ into the expression $\|\Phi_\Lambda(\sigma_\Lambda(T)) - T\|_\text{op}$ gives\[
        \|\Phi_\Lambda(\sigma_\Lambda(T)) - T\|_\op = \|\Phi_\Lambda(\sigma_\Lambda(\Phi_\Lambda(f_\varepsilon))) - \Phi_\Lambda(f_\varepsilon)\|_\op = \|\Phi_\Lambda(\sigma_\Lambda(\Phi_\Lambda(f_\varepsilon)) - f_\varepsilon)\|_\op.
        \]
    Since $\Phi_\Lambda$ is a unital positive linear map, its operator norm satisfies $\|\Phi_\Lambda(h)\|_\op \le \|h\|_\infty$ for all $h \in \A$. Applying this bound, we get
        \[
        \|\Phi_\Lambda(\sigma_\Lambda(T)) - T\|_\op \le \|\sigma_\Lambda(\Phi_\Lambda(f_\varepsilon)) - f_\varepsilon\|_\infty.
        \]
    Now, from (i) applied to $f_\varepsilon$, $
        \|\sigma_\Lambda(\Phi_\Lambda(f_\varepsilon)) - f_\varepsilon\|_\infty \le \kappa_\Lambda L_\A(f_\varepsilon) \le \kappa_\Lambda \left( L_{\Lambda}(T) + \varepsilon \right). $
    Thus, $\|\Phi_\Lambda(\sigma_\Lambda(T)) - T\|_\op \le \kappa_\Lambda \left( L_{\Lambda}(T) + \varepsilon \right)$. Taking $\varepsilon \to 0$ gives the required inequality
        \[
        \|\Phi_\Lambda(\sigma_\Lambda(T)) - T\|_\op \le \kappa_\Lambda L_{\Lambda}(T).
        \]

   To prove $\kappa_\Lambda \to 0$ as $\Lambda \to \infty$, fix $\varepsilon>0$. Since $X$ is compact, $ d(x,z)\leq \varepsilon + \operatorname{diam}(X)\,1_{X\setminus B_\varepsilon(x)}(z).$ Therefore,
        \[
        \kappa_\Lambda \leq \varepsilon+\operatorname{diam}(X)\sup_{x\in X}\mu_x^\Lambda(X\setminus B_\varepsilon(x)).
        \]
    By Theorem ~\ref{thm:delta_x}, $\limsup_{\Lambda\to\infty}\kappa_\Lambda\leq\varepsilon.$ Since \(\varepsilon>0\) is arbitrary, $
    \kappa_\Lambda\to0.$
\end{proof}

\begin{thm}\label{thm:direct_lip}
    Let $(\A, L_\A)$ and $(\A_\Lambda, L_\Lambda)$ be compact quantum metric spaces. Define $L$ on $\A \, \oplus \A_\Lambda$ by \[L(g, T) = \operatorname{max}\left\{ L_\A(g),\, L_\Lambda(T), \, \frac{1}{\kappa_\Lambda}\|T-\Phi_\Lambda(g)\|_{\text{op}} \right\}.\] Then $L$ is a Lip-norm which induces $L_\A$ and $L_\Lambda$.
\end{thm}

\begin{proof}
    Using Theorem ~\ref{thm:bridge} , it would be enough to show that $N(g, T) =\frac{1}{\kappa_\Lambda}\|T-\Phi_\Lambda(g)\|_{\text{op}}$ is a bridge between $(\A, L_\A)$ and $(\A_\Lambda, L_\Lambda)$ . 
    
    Let $(g_1, T_1), (g_2, T_2) \in \A \oplus \mathcal{A}_\Lambda$. Using the reverse triangle inequality for operator norms, we get that
\begin{align*}
    |N(g_1, T_1) - N(g_2, T_2)| &= \frac{1}{\kappa_\Lambda} \left| \|T_1 - \Phi_\Lambda(g_1)\|_{\text{op}} - \|T_2 - \Phi_\Lambda(g_2)\|_{\text{op}} \right| \\
    &\le \frac{1}{\kappa_\Lambda} \|(T_1 - \Phi_\Lambda(g_1)) - (T_2 - \Phi_\Lambda(g_2))\|_{\text{op}} \\
    &\le \frac{1}{\kappa_\Lambda} \left( \|T_1 - T_2\|_{\text{op}} + \|\Phi_\Lambda(g_1 - g_2)\|_{\text{op}} \right).
\end{align*}

    Applying the bound $\|\Phi_\Lambda(g_1 - g_2)\|_{\text{op}} \le \|g_1 - g_2\|_\A$, we obtain
        \[
        |N(g_1, T_1) - N(g_2, T_2)| \le \frac{1}{\kappa_\Lambda} \left( \|g_1        - g_2\|_\A + \|T_1 - T_2\|_{\mathcal{A}_\Lambda} \right).
        \]

    Since $\|g_1 - g_2\|_\A \le \|(g_1 - g_2, T_1 - T_2)\|_{\A \oplus \mathcal{A}_\Lambda}$ and $\|T_1 - T_2\|_{\mathcal{A}_\Lambda} \le \|(g_1 - g_2, T_1 - T_2)\|_{\A \oplus \mathcal{A}_\Lambda}$, it follows that
        \[
        |N(g_1, T_1) - N(g_2, T_2)| \le \frac{2}{\kappa_\Lambda} \|(g_1, T_1) - (g_2, T_2)\|_{\A \oplus \mathcal{A}_\Lambda}.
        \]
    This shows that $N$ is continuous for the norm on $\A \oplus \A_\Lambda$. Clearly, $N(1_X, P_\Lambda) = 0$. Now, let $g \in \A$ and $\delta > 0$ be given. Choose $T = \Phi_\Lambda(g) \in \A_\Lambda$.
        Evaluating $N(g, T)$
        \[
        N(g, \Phi_\Lambda(g)) = \frac{1}{\kappa_\Lambda} \|\Phi_\Lambda(g) - \Phi_\Lambda(g)\|_{\text{op}} = 0.
        \]
    By Lemma \ref{lem:P_morphism},\; $L_{\Lambda}(\Phi_\Lambda(g)) \le L_\A(g)$. Therefore,
        \[\max\left\{ L_{\Lambda}(\Phi_\Lambda(g)), N(g, \Phi_\Lambda(g)) \right\} = \max\left\{ L_{\Lambda}(\Phi_\Lambda(g)), 0 \right\} \le L_\A(g) < L_\A(g) + \delta.\]
    Let $T \in \A_\Lambda$ and $\delta > 0$ be given.
    By definition of $L_{\Lambda}(T)$, there exists a function $g_\delta \in A$ such that
        \[
        \Phi_\Lambda(g_\delta) = T \quad \text{and} \quad L_\A(g_\delta) \le L_{\Lambda}(T) + \delta.
        \]
    Taking $g = g_\delta \in \A$, we get that $N(g_\delta, T)=\frac{1}{\kappa_\Lambda} \|T - \Phi_\Lambda(g_\delta)\|_{\text{op}} = \frac{1}{\kappa_\Lambda} \|T - T\|_\text{op} = 0.$
    Therefore,
    \[  \max\left\{ L_\A(g_{\delta}), N(g_\delta, T) \right\} = \max\left\{ L_\A(g_\delta), 0 \right\} = L_\A(g_\delta) \le L_{\Lambda}(T) + \delta.
        \]
    This completes the proof that $N$ is a bridge.
\end{proof}

We are now in a position to bound the quantum Gromov-Hausdorff distance between $(\A_\Lambda, L_{\Lambda})$ and $(\A, L_\A)$.

\section{Quantum Gromov-Hausdorff convergence}\label{sec:6}
    We embed the state spaces $\mathcal{S}(\A)$ and $\mathcal{S}(\A_\Lambda)$ into $\mathcal{S}(\A \oplus \A_\Lambda)$ as
        \[
        \tilde{\mu}(g, T) = \mu(g), \quad \forall \mu \in \mathcal{S}(\A),
        \]
        \[
        \tilde{\phi}(g, T) = \phi(T), \quad \forall \phi \in \mathcal{S}(\A_\Lambda).
        \]
    The metric $\rho_L$ on $\mathcal{S}(\A \oplus \A_\Lambda)$ between $\tilde{\mu}$ and $\tilde{\phi}$ will be
        \[
        \rho_L(\tilde{\mu}, \tilde{\phi}) := \sup \left\{ |\mu(g) - \phi(T)| : (g, T) \in \A \oplus \A_\Lambda, L(g, T) \le 1 \right\}
        \]
where $L$ is a Lip-norm on $\A \oplus \A_\Lambda$ as defined in Theorem \ref{thm:direct_lip}.

\begin{lem}\label{lem:metric_rho}
    For every state $\phi \in \mathcal{S}(\A_\Lambda)$ and $\mu \in \mathcal{S}(\A)$, there exists a state $\mu_\phi \in \mathcal{S}(\A)$ and $\phi_\mu \in \mathcal{S}(\A_\Lambda)$ respectively, such that $\rho_L(\tilde{\mu}_\phi, \tilde{\phi}) \le \kappa_\Lambda$ and $\rho_L(\tilde{\mu}, \tilde{\phi}_\mu) \le 2 \kappa_\Lambda$. 
\end{lem}

\begin{proof}
    Given $\phi \in \mathcal{S}(\A_\Lambda)$, define $\mu_\phi := \phi \circ \Phi_\Lambda : \A \to \R$. Since $\Phi_\Lambda$ is a positive linear map and $\Phi_\Lambda(1_X) = P_\Lambda$, we have $\mu_\phi(1_X) = \phi(P_\Lambda) = 1$ and $\mu_\phi(g) \ge 0$ whenever $g \ge 0$. Thus $\mu_\phi \in \mathcal{S}(\A)$. Now, let $(g, T) \in \A \oplus \A_\Lambda$ satisfy $L(g, T) \le 1$. By definition of $L$, this implies that $\|T - \Phi_\Lambda(g)\|_\text{op} \le \kappa_\Lambda$. So, 
        \[
        |\mu_\phi(g) - \phi(T)| = |\phi(\Phi_\Lambda(g)) - \phi(T)| = |\phi(\Phi_\Lambda(g) - T)| \le \|\Phi_\Lambda(g) - T\|_\text{op} \le \kappa_\Lambda .
        \]
    Taking the supremum over all $(g, T)$ with $L(g, T) \le 1$ gives $\rho_L(\tilde{\mu}_\phi, \tilde{\phi}) \le \kappa_\Lambda$.
    
    \smallskip
    Given $\mu \in \mathcal{S}(\A)$, define $\phi_\mu := \mu \circ \sigma_\Lambda : \A_\Lambda \to \R$. Since $\sigma_\Lambda$ is a positive linear map with $\sigma_\Lambda(P_\Lambda) = 1_X$, $\phi_\mu(P_\Lambda) = \mu(1_X) = 1$, so $\phi_\mu \in \mathcal{S}(\A_\Lambda)$. Now, let $(g, T) \in \A \oplus \A_\Lambda$ satisfy $L(g, T) \le 1$, which implies $L_\A(g) \le 1$ and $\|T - \Phi_\Lambda(g)\|_\text{op} \le \kappa_\Lambda$. Hence,
        \[
        |\mu(g) - \phi_\mu(T)| = |\mu(g) - \mu(\sigma_\Lambda(T))| = |\mu(g - \sigma_\Lambda(T))| \le \|g - \sigma_\Lambda(T)\|_\infty.
        \]
    Using the triangle inequality and Theorem \ref{thm:comp_approx},
        \[
        \|g - \sigma_\Lambda(T)\|_\infty \le \|g - \sigma_\Lambda(\Phi_\Lambda(g))\|_\infty + \|\sigma_\Lambda(\Phi_\Lambda(g)) - \sigma_\Lambda(T)\|_\infty \le 2\kappa_\Lambda.
        \]
    Taking the supremum over all $(g, T)$ with $L(g, T) \le 1$ establishes $\rho_L(\tilde{\mu}, \tilde{\phi}_\mu) \le 2 \kappa_\Lambda$.
\end{proof}

By assembling quantum bridges and positivity-preserving weights, we complete the proof of Theorem \ref{thm:main_2} and Theorem \ref{thm:main_3}.

\begin{proof}[Proof of Theorem ~\ref{thm:main_2}]\sloppy
    By Definition ~\ref{def:quantum}, the quantum Gromov-Hausdorff distance is bounded above by the Hausdorff distance $\text{dist}_H^{\rho_L}$ between the embedded state spaces
        \[
        \text{dist}_q\left( (\A, L_\A), (\A_\Lambda, L_{\Lambda}) \right) \le \text{dist}_H^{\rho_L}\left( \mathcal{S}(\A), \mathcal{S}(\A_\Lambda) \right).
        \]
    Let $L$ be a Lip-norm on $\A \oplus \A_\Lambda$ as defined in Theorem \ref{thm:direct_lip}, then the Hausdorff distance with respect to metric $\rho_L$ between $\mathcal{S}(\A)$ and $\mathcal{S}(\A_\Lambda)$ is defined as 
        \[
        \text{dist}_H^{\rho_L}\left( \mathcal{S}(\A), \mathcal{S}(\A_\Lambda) \right) = \max \left\{ \sup_{\phi \in \mathcal{S}(\A_\Lambda)} \inf_{\mu \in \mathcal{S}(\A)} \rho_L(\tilde{\mu}, \tilde{\phi}), \, \sup_{\mu \in \mathcal{S}(\A)} \inf_{\phi \in \mathcal{S}(\A_\Lambda)} \rho_L(\tilde{\mu}, \tilde{\phi}) \right\},
        \] 
        where $\tilde{\mu}$ and $\tilde{\phi}$ denote the image of $\mu$ and $\phi$ in $\mathcal{S}(\A \oplus \A_\Lambda)$.
    Applying Lemma \ref{lem:metric_rho}, we get that 
        \[
        \sup_{\phi \in \mathcal{S}(\A_\Lambda)} \inf_{\mu \in \mathcal{S}(\A)} \rho_L(\tilde{\mu}, \tilde{\phi}) \le \kappa_\Lambda,
        \]
        \[
        \sup_{\mu \in \mathcal{S}(\A)} \inf_{\phi \in \mathcal{S}(\A_\Lambda)} \rho_L(\tilde{\mu}, \tilde{\phi}) \le 2 \kappa_\Lambda.
        \]
    Therefore, $\text{dist}_H^{\rho_L}\left( \mathcal{S}(\A), \mathcal{S}(\A_\Lambda) \right) \le 2 \kappa_\Lambda$, which implies $\text{dist}_q\left( (\A, L_\A), (\A_\Lambda, L_{\Lambda}) \right) \le 2 \kappa_\Lambda.$
        By Theorem \ref{thm:comp_approx}, $\kappa_\Lambda \to 0$ as $\Lambda \to \infty$. Taking the limit $\Lambda \to \infty$
        \[
        \lim_{\Lambda \to \infty} \text{dist}_q\left( (\A, L_\A), (\A_\Lambda, L_{\Lambda}) \right) = 0.
        \]
    This completes the proof of quantum Gromov-Hausdorff convergence.
\end{proof}

We complete this section with a concrete example, showing how Theorem \ref{thm:main_3} follows by combining the previous results.

\begin{proof}[Proof of Theorem \ref{thm:main_3}]
    By Proposition \ref{prop:jacobi_hg}, the interval $[-1, 1]$ equipped with the normalized Jacobi measure forms a compact commutative hypergroup whose characters are given by normalized Jacobi polynomials in Theorem \ref{thm:charact_Rn}, while Theorem \ref{thm:example} establishes the existence of a family of positivity-preserving summability weights using order-5 Cesàro weights. Furthermore, Theorem \ref{thm:main_1} guarantees that each spectral truncation $(A_N,L_N)$ forms a valid finite-dimensional compact quantum metric space, allowing us to directly apply Theorem \ref{thm:main_2} to conclude the convergence as $N \to \infty$.
 \end{proof}


\begin{thebibliography}{99}

    \bibitem{AG76} R. Askey and G. Gasper, {\em Positive Jacobi polynomial sums. II.}, Amer. J. Math. 98 (1976), no. 3, 709--737.

    \bibitem{AK26} A. Austad and D. Kyed, {\em Quantum metrics from length functions on quantum groups}, J. Funct. Anal. 290 (2026), no. 4, 111256.


    \bibitem{BH95} W. R. Bloom and H. Heyer, {\em Harmonic analysis of probability measures on hypergroups}, De Gruyter Studies in Mathematics 20, Walter de Gruyter \& Co., Berlin, 1995.

    \bibitem{B51} F. Brafman, {\em Generating functions of Jacobi and related polynomials}, Proc. Amer. Math. Soc. 2 (1951), 942--949.
		
	\bibitem{Burago} D. Burago, Y. Burago and S. Ivanov, {\em A Course in Metric Geometry}, Graduate Studies in Mathematics, vol. 33, American Mathematical Society, 2001.

    \bibitem{CGL11} E. A. Carlen, S. J. Geronimo and M. Loss, {\em On the Markov sequence problem for Jacobi polynomials}, Adv. Math. 226 (2011), no. 4, 3426--3466.

    \bibitem{CE77} M. D. Choi and E. G. Effros, {\em Injectivity and operator spaces}, J. Funct. Anal. 24 (1977), no. 2, 159--209.
		
    \bibitem{Connes} A. Connes, {\em Noncommutative Geometry}, Academic Press, Inc., San Diego, CA, 1994.

	\bibitem{CvS21} A. Connes and W. D. van Suijlekom, {\em Spectral Truncations in Noncommutative Geometry and Operator Systems}, Comm. Math. Phys. 383 (2021), no. 3, 2021--2067.

    \bibitem{Dunkl73} C. F. Dunkl, {\em The measure algebra of a locally compact hypergroup}, Trans. Amer. Math. Soc. 179 (1973), 331--348.

    \bibitem{ES25} Y. Gaudillot-Estrada and W. D. van Suijlekom, {\em Convergence of spectral truncations for compact metric groups}, Int. Math. Res. Not. IMRN (2025), no. 13, 9.

    \bibitem{GG71} G. Gasper, {\em Positivity and the convolution structure for Jacobi series}, Ann. of Math. Second series 93 (1971), 112--118.

    \bibitem{GG72} G. Gasper, {\em Banach algebras for Jacobi series and positivity of a kernel}, Ann. of Math. Second series 95 (1972), 261--280.

    \bibitem{Gegen75} L. Gegenbauer, \"{U}ber einige bestimmte Integrale, Sitz. Math. Natur. Klasse Akad. Wiss. Wien 70 (1875) 433–-443.

    \bibitem{Hek22} E. Hekkelman, {\em Truncated geometry on the circle}, Lett. Math. Phys. 112 (2022), no.2, 20.

    \bibitem{Jewett75} R. I. Jewett, {\em Spaces with an abstract convolution of measures}, Adv. Math. 18 (1975), no. 1, 1--101.

    \bibitem{KK25} J. Kaad and D. Kyed, {\em The quantum metric structure of quantum SU(2)}, Memoirs of the EMS, 2025.

	\bibitem{Kerr03} D. Kerr, {\em Matricial quantum Gromov-Hausdorff distance}, J. Funct. Anal. 205 (2003), no. 1, 132--167.

    \bibitem {KL09} D. Kerr and H. Li, {\em On Gromov-Hausdorff convergence for operator metric spaces}, J. Operator Theory 62 (2009), 83--109.
		

    \bibitem{Leim} M. Leimbach, {\em Convergence of Peter-Weyl Truncations of Compact Quantum Groups}, J. Noncommut. Geom. (2025), \url{https://ems.press/content/serial-article-files/51901}.
	
	\bibitem{LeSu24} M. Leimbach and W. D. van Suijlekom, {\em Gromov-Hausdorff convergence of spectral truncations for tori}, Adv. Math. 439 (2024), 109496.

    \bibitem{Li09} H. Li, {\em Compact quantum metric spaces and ergodic actions of compact quantum groups}, J. Funct. Anal. 256 (2009), 3368--3408.

    \bibitem{Marty34} F. Marty, {\em Sur une generalization de la notion de groups}, 8th Congress of Scandinavian Mathematicians, Stockholm, 14-18 August (1934), 45--49.
    

    \bibitem{Rie98} M. A. Rieffel, {\em Metrics on states from actions of compact groups}, Doc. Math. 3 (1998), 215--229.

    \bibitem{Rie00} M. A. Rieffel, {\em Gromov-Hausdorff distance for quantum metric spaces}, Mem. Amer. Math. Soc. 168 (2004),  1--65.
	
    \bibitem{Rie2023} M. A. Rieffel, {\em Convergence of Fourier truncations for compact quantum groups and finitely generated groups}, J. Geom. Phys. 192 (2023), 104921.

    \bibitem{Rie04} M. A. Rieffel, {\em Matrix algebras converge to the sphere for quantum Gromov-Hausdorff distance}, Mem. Amer. Math. Soc. 168 (2004), 67--91.

    \bibitem{Ross78} K. A. Ross, {\em Centers of hypergroups}, Trans. Amer. Math. Soc. 243 (1978), 251--269.

    \bibitem{Walter21} W. D. van Suijlekom, {\em Gromov-Hausdorff convergence of state spaces for spectral truncations}, J. Geom. Phys. 162 (2021), 104075.

    \bibitem{Szego} G. Szeg\oldH o, {\em Orthogonal polynomials}, Fourth Edition,  Amer. Math. Soc. Colloq. Pub1., vol. 23, Amer. Math. Soc, Providence, R. I., (1975). 

    

    \bibitem{Trav94} G. Travaglini, {\em Fej\'er kernels for Fourier series on {${\mathbb{T}^n}$} and on compact Lie groups}, Math. Z. 216 (1994), 265--281.

    \bibitem{Vrem79} R. C. Vrem, {\em Harmonic analysis on compact hypergroups}, Pacific J. Math. 85 (1979), no. 1, 239--251.
		

    \bibitem{Wat33} G. N. Watson, {\em Notes on Generating Functions of Polynomials: (3) Polynomials of Legendre and Gegenbauer}, J. London Math. Soc. 8 (1933), no. 4, 289--292.  

    



\end{thebibliography}
\end{document}